\documentclass[11pt]{article}
\usepackage[T1]{fontenc}
\usepackage[utf8]{inputenc}
\usepackage{lmodern,amsmath,amssymb,amsthm,mathtools,mathrsfs}
\usepackage[margin=1in]{geometry}
\usepackage[hidelinks]{hyperref}

\newtheorem{theorem}{Theorem}[section]
\newtheorem{proposition}[theorem]{Proposition}
\newtheorem*{citedtheorem}{Theorem}
\newtheorem{lemma}[theorem]{Lemma}
\newtheorem{corollary}[theorem]{Corollary}
\theoremstyle{definition}

\theoremstyle{remark}

\newcommand{\PP}{\mathbf P}
\newcommand{\OO}{\mathcal O}
\newcommand{\QQ}{\mathbf Q}
\newcommand{\ZZ}{\mathbf Z}

\newcommand{\Vbundle}{\OO(dL_{\delta,\mathbf s})}

\DeclareMathOperator{\Sym}{Sym}
\DeclareMathOperator{\Nm}{Nm}
\DeclareMathOperator{\ind}{ind}

\DeclareMathOperator{\Pic}{Pic}

\title{A Classical Proof of Vojta’s Conjecture for Blowups of Abelian Surfaces and Silverman’s GCD Conjecture for Elliptic Divisibility Sequences}
\author{Aaron Levin}
\date{}
\begin{document}
\maketitle
\begin{abstract}
We prove Vojta's conjecture for rational points on smooth blowups of abelian surfaces along zero-dimensional closed subschemes. The main estimate bounds the height associated to the origin. As a consequence, we obtain Silverman's conjectural gcd bound for elliptic divisibility sequences.

Our proof uses classical methods of Diophantine approximation, principally the Faltings–Vojta method, and is independent of the recently announced general proofs of Vojta’s conjecture.
\end{abstract}

\section{Introduction}
Let $A$ be an abelian surface over a number field $k$, and let
$\pi:\operatorname{Bl}_Y A\to A$ be the blowup along a closed subscheme $Y$ of codimension
two in $A$. Write $X=\operatorname{Bl}_Y A$ and $E$ for the exceptional Cartier divisor, defined by
$\mathcal I_Y\OO_X=\OO_X(-E)$. For an effective Cartier divisor $D$ on $X$ and
a finite set of places $S$ of $k$, write $m_{D,S}$ for the sum over $S$ of the normalized local Weil
functions of $D$. Our first result gives a strong version of Vojta's conjecture for rational points on a blowup of an abelian surface.

\begin{theorem}[Vojta's Conjecture for Blowups of Abelian Surfaces]\label{thm:intro-blowup}
Let $X=\operatorname{Bl}_Y A$ and $E$ be as above, let $D$ be an
effective Cartier divisor on $X$, and let $H$ be an ample divisor on $X$.
For every $\epsilon>0$ there is a proper Zariski closed subset
$Z\subset X$ containing $\operatorname{Supp}(D+E)$
such that, for every finite extension $F/k$ and every finite set $S$
of places of $F$,
\[
 m_{D,S}(x)+h_E(x)\le \epsilon h_H(x)+O(1)
\]
for all points $x\in X(F)\setminus Z$. The implied constant may depend on $F$, $S$, and $\epsilon$.

If $X$ is smooth and $D$ is a reduced normal crossings divisor, then,
after possibly enlarging $Z$, Vojta's inequality holds in the form
\[
 m_{D,S}(x)+h_{K_X}(x)\le \epsilon h_H(x)+O(1)
\]
for all points $x\in X(F)\setminus Z$.
\end{theorem}

For example, let $C$ be a smooth projective curve over $k$ of genus two.
The Abel map $P+Q\mapsto[P+Q-K_C]$ identifies the symmetric square $\Sym^2 C$ with the
blowup of the Jacobian $\operatorname{Jac}(C)$ at the origin, with canonical class
represented by the exceptional curve \cite[\S3]{FTL}. Thus
Theorem~\ref{thm:intro-blowup} gives Vojta's inequality on $\Sym^2 C$
for every such curve $C$.

The proximity term in Theorem~\ref{thm:intro-blowup} is controlled by
Faltings' approximation theorem on $A$, while the estimate for the exceptional
divisor reduces, by translation, to the following bound at a single
point. Write $h_0$ for the height associated to the
origin of $A$. Up to a bounded function, $h_0(z)$ is the height of the
exceptional divisor evaluated at the lift of $z$ to
$\operatorname{Bl}_0 A$.

\begin{theorem}\label{surf:thm:main}
Let $L$ be a symmetric ample line bundle on $A$, with associated canonical height
$\widehat h_L$. For $\epsilon>0$, let $Z_\epsilon$ be the (finite) union of the
elliptic subgroups $G\subset A_{\overline k}$ with $L\cdot G<1/\epsilon$.
For every finite extension $F/k$,
\[
 h_0(z)\le\epsilon\widehat h_L(z)+O_{\epsilon,F}(1)
\]
for all points $z\in A(F)\setminus(\{0\}\cup Z_\epsilon)$. If $G$ is such a subgroup defined over $F$ and with positive
rank over $F$, then $h_0-\epsilon\widehat h_L$ is unbounded above on
$G(F)\setminus\{0\}$.
\end{theorem}

In particular, on a geometrically simple abelian surface the estimate
holds at every rational point other than the origin.

\paragraph{Elliptic divisibility sequences.}
Let $E_1,E_2/\QQ$ be elliptic curves given by minimal integral Weierstrass
equations. For a nonzero rational point $P$ on either curve, write
$x_P=A_P/D_P^2$ in lowest terms with $D_P>0$, and put
$H(P)=\max\{|A_P|,D_P^2\}$. The following corollary proves the conclusion of
Silverman's conditional theorem on $E^2$ \cite[Theorem 3]{SilvermanGCD}
and allows the two curves to be distinct.

\begin{corollary}\label{surf:cor:ellipticdivisibility}
For every $\epsilon>0$ there is a proper closed subset
$Z_\epsilon\subset E_1\times E_2$ such that
\[
 \gcd(D_P,D_Q)\le \bigl(H(P)H(Q)\bigr)^\epsilon
\]
for all nonzero $P\in E_1(\QQ)$ and $Q\in E_2(\QQ)$ with
$(P,Q)\notin Z_\epsilon$. One may take $Z_\epsilon$ to be a finite
set of points together with the elliptic subgroups $G$ satisfying
$\deg(\pi_1|_G)+\deg(\pi_2|_G)\le 1/(2\epsilon)$, where $\pi_i$
are the projections and a constant projection has degree zero.
In particular, when $E_1=E_2=E$ and $E$ has no complex multiplication,
these subgroups are the images of $T\mapsto(mT,nT)$ for coprime
integers $m,n$ with $m^2+n^2\le 1/(2\epsilon)$.
\end{corollary}

For $\ZZ$-linearly independent $P,Q\in E(\QQ)$, the corollary and
Siegel's theorem give Silverman's two-index estimate
\cite[Example 2]{SilvermanGCD}. For every $\epsilon>0$,
\[
 \gcd(D_{mP},D_{nQ})\le C_{\epsilon,E,P,Q}
       \max\{D_{mP},D_{nQ}\}^{\epsilon}\qquad(m,n\ge1).
\]
Similarly, if $(P,Q)$ generates a Zariski-dense subgroup of
$E_1\times E_2$, then $\log\gcd(D_{nP},D_{nQ})=o(n^2)$.
This holds for any pair of nontorsion points when the curves are
not geometrically isogenous. Section~\ref{surf:sec:divisibility}
also gives the abelian divisibility sequence formulation.

\paragraph{Previous results.}
Bugeaud, Corvaja, and Zannier \cite{BCZ} proved that
$\log\gcd(a^n-1,b^n-1)=o(n)$ for multiplicatively independent integers
$a,b>1$. Silverman \cite{SilvermanGCD} related this estimate to the
height of $(a^n,b^n)$ with respect to the identity $(1,1)$ and to
Vojta's conjecture on blowups. Corvaja and Zannier \cite{CZ} obtained
more general gcd estimates for $S$-units (see also \cite{HernandezLuca}),
yielding a version of Vojta's conjecture for $S$-integral points on
blowups of $\mathbf G_m^2$. The author \cite{LevinGCD} proved the
higher-dimensional analogue for blowups of $\mathbf G_m^n$ along
closed subschemes of codimension at least two. For further results in this
direction see \cite{GrieveWang,HuangLevin,WY,Xiao,Yasufuku}.

Silverman \cite{SilvermanGCD} developed a general theory of gcd heights
and deduced a growth bound for abelian divisibility sequences from
Vojta's conjecture \cite[Proposition 9]{SilvermanGCD}.
For an elliptic curve $E/k$, McKinnon \cite{McKinnonBlowup} proved a
blowup inequality for pairs in $\Gamma\times\Gamma$, where
$\Gamma\subset E(k)$ is a cyclic $\operatorname{End}_k(E)$-module
(see \cite[Theorem 3.6]{LevinMcKinnon}). 

Over a function field $K$ of one variable in characteristic zero,
Guoquan Gao \cite{GaoGCD} proved the analogue of the gcd
inequality for abelian varieties $A/K$ of arbitrary dimension. Divisibility sequences on elliptic curves and semiabelian schemes were studied in \cite{BCT,GHT,SilvermanFF}. Results for tori over function fields include \cite{AilonRudnick,CLZ,CZff,CZp,GNSW,SilvermanTorus}.

In Nevanlinna theory the analogue of the gcd estimate holds for
semiabelian varieties of arbitrary dimension. Let $f:\mathbf C\to A$
be a Zariski-dense entire curve in a complex semiabelian variety and let
$Y\subset A$ be a reduced closed subvariety of codimension at least two.
By the Main Theorem~(ii) of Noguchi, Winkelmann, and Yamanoi
\cite{NWY}, there is a compactification of $A$ in which the
Nevanlinna characteristic of $f$ relative to the closure of $Y$
is at most $\epsilon T_f(r)$ for every $\epsilon>0$ outside a set of
radii of finite measure depending on $\epsilon$. Taking $Y=\{0\}$
gives the analogue of Theorem~\ref{surf:thm:main} in dimension two.
For algebraic tori, Wang and the author \cite{LevinWang} proved
Nevanlinna-theoretic gcd estimates for analytic functions, including
estimates for moving targets.

For other approaches to
rational points on symmetric squares of curves, see
\cite{AbramovichHarris,DebarreFahlaoui,HarrisSilverman}.

\paragraph{Recent developments.}
In December 2026, two proofs of effective versions of Vojta's
conjecture with truncated counting functions for points of bounded
degree were announced. The first, announced on December 7, is due
to Levent Alp\"oge and a collaborator, making extensive use of
Claude. The second, released on December 12, is due to OpenAI
\cite{OpenAIVojta}. The proof given in the present paper, which uses classical methods
of Diophantine approximation, was obtained independently of both
developments and was essentially complete by October 2026.

\paragraph{Outline of the proof.}
We follow the
Thue--Siegel--Roth strategy of Faltings and Vojta
\cite{Faltings,Vojta}. Starting with points for which $h_0(z)$ is
large relative to $\widehat h_L(z)$, we choose points lying in a narrow cone in the real
vector space spanned by the Mordell--Weil group. On the
corresponding power of $A$, we use a line bundle built from weighted
differences of the coordinates, with a small positive ample term, and
we require the auxiliary section to vanish to
high order when any coordinate is the origin. 

Dill's differentiation estimate \cite[\S5]{Dill} gives a lower bound for the index of the auxiliary section at the chosen tuple. We multiply this section by a section of a complementary bundle
and take the norm under a finite projection to a product of projective
spaces. This allows us to apply Faltings' product theorem in R\'emond's form \cite[Theorem 5.6]{Remond}. On a surface this gives a curve of bounded degree
through one of the chosen points. The height of this point can be made
arbitrarily large compared with the height of the curve. If the curve is
defined over the chosen number field, McQuillan's theorem \cite{McQuillan}
bounds the height of the point in terms of the Chow height of the curve,
except on elliptic translates. Otherwise the point also lies on a distinct
Galois conjugate of the curve, and arithmetic B\'ezout gives the same
bound. We treat elliptic translates by projection to the quotient and
compute the origin height on elliptic subgroups directly. Section~\ref{sec:reduction}
gives the argument assuming the results of Sections~\ref{sec:mixed}--\ref{sec:extraction}, which
construct the auxiliary section and prove the bounded-degree assertion.

\paragraph{Acknowledgments.}
The overall strategy of the proof is due to the author. Several of the
individual proofs were developed through discussions with ChatGPT
 and Claude. 

\section{Reduction to curves of bounded degree}\label{sec:reduction}
\paragraph{Conventions.}
Replacing $L$ by $L^{\otimes n}$ and $\epsilon$ by $\epsilon/n$
preserves both $\epsilon\widehat h_L$ and the condition
$\epsilon(L\cdot G)<1$. We may therefore assume that $L$ is very
ample and normally generated. All heights are absolute and logarithmic. Fix embedding coordinates
$X_0,\ldots,X_N$ over $k$ with $0=[1:0:\cdots:0]$, and write $h_L$
for their projective height. For a finite extension $F/k$ and $v\in M_F$ above the place $w$ of
$\QQ$, let $|\cdot|_v$ extend the standard absolute value at $w$ and put
$n_v=[F_v:\QQ_w]/[F:\QQ]$. For $z=[x_0:\cdots:x_N]\in A(F)\setminus\{0\}$, define
\begin{equation}\label{eq:origin-height}
 \lambda_{0,v}(z)=\log\frac{\max_{0\le j\le N}|x_j|_v}
                              {\max_{1\le j\le N}|x_j|_v},
 \qquad
 h_0(z)=\sum_{v\in M_F}n_v\lambda_{0,v}(z).
\end{equation}
The ratios are invariant under rescaling the coordinates, and the
local degree formula makes the sum unchanged under extension of $F$.
The sections $X_1,\ldots,X_N$ generate the origin ideal twisted by $L$,
so these are Weil functions for that ideal. Silverman's height machinery
\cite{SilvermanDistance} gives
$h_E(\widetilde z)=h_0(z)+O(1)$, monotonicity under inclusion of
centers, additivity under products of ideals, and functoriality
under pullback of ideals. For a subvariety $V$ of $A$, its Chow height $h_{\mathrm{Ch}}(V)$
is the absolute logarithmic projective height of the coefficient vector
of its Chow form in the fixed embedding. Similarly, $h_{\rm coeff}$
denotes the projective height of the coefficient vector of a polynomial
or of the concatenated coefficient vectors of a tuple of polynomials.
For fixed ambient dimension and bounded degree, the arithmetic height
in the B\'ezout inequality differs from $h_{\mathrm{Ch}}$ by $O(1)$.
Indeed, the finite-place norms of the Chow form are the coefficient
maxima, and at infinity the logarithmic integral defining the height
differs from the log coefficient maximum by a bounded amount for
forms of bounded multidegree \cite{BGS,PhilipponIII}.

The following proposition extracts a hypersurface of bounded degree
through a point whose height is arbitrarily large relative to the
Chow height of the hypersurface. On a surface this hypersurface is a
curve. We prove the proposition in Sections~\ref{sec:mixed}--\ref{sec:extraction}.

\begin{proposition}[Hypersurface extraction]\label{surf:prop:gcdcurve}
Let $A/k$ be an abelian variety of dimension $g\ge2$ with a fixed
symmetric very ample normally generated $L$. For every $\epsilon>0$
there is a degree bound $B$ with the following property over every
finite extension $F/k$. If an infinite set
$\Sigma\subset A(F)\setminus\{0\}$ satisfies
$h_0(z)\ge\epsilon\widehat h_L(z)$ for every $z\in\Sigma$, then for every $M_0>0$ there
are $z\in\Sigma$ and a geometrically integral hypersurface
$V\subset A_{\overline k}$ through
$z$ such that
\[
 \deg_L V\le B,\qquad \widehat h_L(z)>M_0(1+h_{\mathrm{Ch}}(V)).
\]
\end{proposition}

To bound the heights of rational points on the curves obtained by
extraction, we use the following theorem of McQuillan.

\begin{citedtheorem}[McQuillan {\cite[Theorem 0.1]{McQuillan}}, height form]
Let $A$ be an abelian variety over a number field $k$ with a symmetric
ample line bundle $L$, let $T$ be a projective variety over $k$ with a
height $h_T$ from a fixed projective embedding, and let $W\subset A\times T$ be a closed
subvariety. For each finite extension $F/k$ there is a constant $C_F$
such that, for every $t\in T(F)$ and $z\in W_t(F)$, there is a translate
$a+G\subset W_t$ of an abelian subvariety containing $z$, with
\[
 \widehat h_L(a)\le C_F(1+h_T(t)).
\]
\end{citedtheorem}

For fixed $F$, McQuillan writes
\[
 W_t(F)=\bigcup_j\bigl(b_{t,j}+A'_{t,j}(F)\bigr)
\]
as a finite union for each $t\in T(F)$. As $t$ varies, the
$A'_{t,j}$ belong to a finite list of abelian subvarieties.
Moreover, only finitely many distinct points $b_{t,j}$ fail the
linear height bound in terms of $h_T(t)$. We absorb their heights
into $C_F$ and use $\widehat h_L=h_L+O(1)$.
To obtain the geometric inclusion, choose a coset
$b+A'(F)$ in this union containing $z$. Let $G$ be the
identity component of the Zariski closure of $A'(F)$. Then
$z+G\subset W_t$, and some positive multiple of $z-b$ belongs to $G$.
Since multiplication by any positive integer is surjective on
$G(\overline k)$, we have $z-b\in\tau+G$ for a torsion point $\tau$.
Thus we may take $a=b+\tau$, with $\widehat h_L(a)=\widehat h_L(b)$.

The following lemma also treats curves whose Chow points are not
$F$-rational.

\begin{lemma}\label{lem:cosets}
Let $A/k$ be an abelian surface and fix a positive integer $B$.
There is a finite list of proper abelian subvarieties of $A_{\overline k}$
(including $0$) with the following property. For each finite extension
$F/k$ there is a constant $C_F$ such that for every integral curve
$V\subset A_{\overline k}$ of degree at most $B$ and every $z\in V\cap A(F)$
there is a coset $a+G\subset V$ containing $z$, with $G$ on the list and
$\widehat h_L(a)\le C_F(1+h_{\mathrm{Ch}}(V))$.
\end{lemma}
\begin{proof}
Write $d=\deg_L V\le B$. First suppose that $V$ is defined over $F$.
Its Chow point $t=[V]$ is then $F$-rational. On the projective Chow
variety of effective one-cycles of degree $d$ on $A$, the closed
incidence correspondence has fiber over $t$ with support $V$
\cite[(1.3.1)]{KollarChow}. Apply McQuillan's theorem to this
correspondence, using the Chow embedding, so that
$h_T(t)=h_{\mathrm{Ch}}(V)$. If the incidence correspondence is
reducible, apply the theorem to a component containing $(z,t)$.
The finitely many components for $d\le B$ are all defined over a
single finite extension $k'$ of $k$. Working over $Fk'$ and
taking the maximum of the resulting constants gives a bound uniform
in $V$ and $z$.

If $V$ is not defined over $F$, choose $\sigma\in
\operatorname{Gal}(\overline k/F)$ with $V^\sigma\ne V$.
Since $z$ is fixed by $\sigma$, it is an isolated point of
$V\cap V^\sigma$. The two curves have the same degree and the same
absolute Chow height in our embedding over $k$. The arithmetic B\'ezout inequality
\cite[Theorem 3]{PhilipponIII} bounds the sum of the heights of
all irreducible components of $V\cap V^\sigma$, even when the
intersection is improper in $\PP^N$. Since both degrees are at most
$B$, its application to the component $\{z\}$ gives
\[
 h_L(z)\ll_{A,L,B}1+h_{\mathrm{Ch}}(V).
\]
As $\widehat h_L=h_L+O(1)$, we may take $a=z$ and $G=0$.

Finally, if $G\ne0$, the inclusion $a+G\subset V$ forces $a+G=V$
because $V$ is an integral curve. Translation preserves numerical
equivalence, so $\deg_L G=d\le B$. The trivial subgroup together with
the finitely many geometric elliptic subgroups of $L$-degree at most
$B$ \cite{Bertrand,Guerra} thus gives a list independent of $F$.
\end{proof}

We use the following elementary lemma to control the height on elliptic subgroups.

\begin{lemma}\label{surf:lem:subgroupgcd}
Let $G\subset A_{\overline k}$ be an elliptic subgroup, and let
$d_G=L\cdot G$. Then for all $z\in G(\overline k)\setminus\{0\}$,
\[
 h_0(z)=d_G^{-1}\widehat h_L(z)+O_G(1).
\]
\end{lemma}
\begin{proof}
The origin ideal of $A$ restricts to the ideal of the reduced origin of
$G$. By functoriality, $h_0$ restricts on $G$ to a Weil height for the
divisor $(0)$, which differs from the canonical height
$\widehat h_{(0)}$ by a bounded function. The restriction $L|_G$ is
symmetric of degree $d_G$, so $L|_G\otimes\OO_G(-d_G(0))$ is a symmetric
line bundle of degree zero, hence of order at most two, and its
canonical height vanishes. Therefore
$\widehat h_L|_G=\widehat h_{L|_G}=d_G\,\widehat h_{(0)}$.
\end{proof}

Combining these results yields a proof of Theorem~\ref{surf:thm:main}.

\begin{proof}[Proof of Theorem~\ref{surf:thm:main}]
Fix $\epsilon>0$, and choose $B$ as in
Proposition~\ref{surf:prop:gcdcurve}.
Take the finite list in Lemma~\ref{lem:cosets}, and let $Z_B$
be the union of its elliptic members. Independently, the elliptic
subgroups of any bounded degree form a finite set
\cite{Bertrand,Guerra}, so $Z_\epsilon$ is a finite union of curves and is Galois stable.
Fix $F$. Choose the quotient heights once for all members of the list. For each $G$ on the list let $u:A\to A/G$ be the
quotient (allowing $G=0$). If $z\in a+G$ and $z\notin G$, then
\[
 h_0(z)\le h_{0,A/G}(u(z))+O_G(1)
       =h_{0,A/G}(u(a))+O_G(1)\ll_G 1+\widehat h_L(a).
\]
Indeed, $\{0\}\subseteq u^{-1}(0)$ as closed subschemes, so monotonicity
and functoriality give the first inequality. For the last, the height
of the origin on $A/G$ is bounded above by an ample height up to a
constant. Its pullback to $A$ is bounded above by a multiple of
$\widehat h_L$ up to $O_G(1)$.

If infinitely many $z\in A(F)\setminus(Z_B\cup\{0\})$ satisfy
$h_0(z)\ge\epsilon\widehat h_L(z)$, apply extraction to this set with
arbitrarily large $M_0$. For the resulting $V,z$, take $a+G$ as in
Lemma~\ref{lem:cosets}. Since $z\notin G$, the quotient inequality gives
\[
 \epsilon\widehat h_L(z)\le h_0(z)\ll_G 1+\widehat h_L(a)
 \le (1+C_F)(1+h_{\mathrm{Ch}}(V)).
\]
Taking the maximum over the finite list gives
$\epsilon\widehat h_L(z)\le C'_F(1+h_{\mathrm{Ch}}(V))$,
contradicting extraction for $M_0>C'_F/\epsilon$. Thus the desired
inequality holds outside $Z_B\cup\{0\}$ after absorbing finitely
many points into its additive constant.

Now let $G$ be a component of $Z_B$ with $L\cdot G\ge1/\epsilon$. By
Lemma~\ref{surf:lem:subgroupgcd}, for all $z\in G(\overline k)\setminus\{0\}$,
\[
 h_0(z)=\frac{\widehat h_L(z)}{L\cdot G}+O_G(1)\le\epsilon \widehat h_L(z)+O_G(1).
\]

Taking the maximum of the finitely many $O_G(1)$ terms and combining with the estimate off $Z_B$ gives the asserted bound on $A(F)\setminus(\{0\}\cup Z_\epsilon)$.

For the final statement of the theorem, let $G$ be an elliptic subgroup with
$d_G=L\cdot G<1/\epsilon$, defined over $F$, and let $P\in G(F)$ be a
nontorsion point. By Lemma~\ref{surf:lem:subgroupgcd},
\[
 h_0(nP)-\epsilon \widehat h_L(nP)=\bigl(d_G^{-1}-\epsilon\bigr)n^2\widehat h_L(P)+O_G(1),
\]
which is unbounded since $\widehat h_L(P)>0$. Since every elliptic subgroup has a
nontorsion point over a suitable finite extension, no member of
$Z_\epsilon$ can be omitted from a field-independent exceptional set.
\end{proof}

\section{The mixed bundle}\label{sec:mixed}
In Sections~\ref{sec:mixed}--\ref{sec:extraction} we prove
Proposition~\ref{surf:prop:gcdcurve}. Write $g=\dim A\ge2$ and
$q=L^g/g!$. In these sections $k$ denotes the chosen finite extension.
We fix the embedding, projection and coordinate relations over the
original ground field. Fix $m\ge2$, rational $0<\delta\le1$, and positive integer
weights $\mathbf s=(s_1,\ldots,s_m)$. Let $p_i:A^m\to A$ be the
projections. Following Vojta
\cite[(9.2)]{Vojta}, identify $L$ with its divisor class and put
\[
 L_{\delta,\mathbf s}
 =\sum_{i<j}(s_ip_i-s_jp_j)^*L
   +\delta\sum_i s_i^2p_i^*L.
\]
For a sufficiently divisible positive integer $d$, set
\[
 d_i=ds_i^2,\qquad S_d=\sum_i d_i.
\]
The mixed line bundle is
\[
 \Vbundle
 =\bigotimes_i p_i^*L^{\delta d_i}\otimes
  \bigotimes_{i<j}(s_ip_i-s_jp_j)^*L^d.
\]
We use this notation throughout. In particular $d$ is the common
scaling parameter, whereas $d_i$ are the block degrees. The positive term with coefficient $\delta$ will allow us to
impose vanishing along the coordinate fibers.

Write $D=dL_{\delta,\mathbf s}$ and $P_i=p_i^*L$ for numerical
divisor classes. Each difference term is nef, while
$\delta\sum_i d_iP_i$ is ample, so $D$ is ample. Ample bundles on
abelian varieties have no higher cohomology \cite[\S16]{Mumford};
hence Riemann--Roch \cite[Theorem 13.3]{Milne} computes their sections
by top intersection. We need only the following coarse positivity bound:
\begin{equation}\label{eq:nef-block}
 B_i:=D-a_iP_i\ \text{is nef},\qquad a_i=\frac{\delta m}{2}d_i.
\end{equation}
Indeed, for homomorphisms $\alpha,\beta:A^m\to A$, the
parallelogram identity gives
\[
 (\alpha-\beta)^*L+\delta\beta^*L-\frac\delta2\alpha^*L
 \equiv\frac\delta2(\alpha-2\beta)^*L
       +(1-\delta)(\alpha-\beta)^*L.
\]
The right side is nef because $0<\delta\le1$. Set
$\alpha=[s_i]p_i$, $\beta=[s_j]p_j$, sum over $j\ne i$, and
multiply by $d$. The unused terms of $D$ are nef, and the resulting
coefficient in block $i$ is $\delta(m+1)d_i/2\ge a_i$, which proves
\eqref{eq:nef-block}.

Let $F_i=p_i^{-1}(0)$ and $r_i=h^0(F_i,D|_{F_i})$. Since
$B_i|_{F_i}=D|_{F_i}$ is ample, Riemann--Roch on $F_i$ gives
$r_i=(B_i|_{F_i})^{gm-g}/(gm-g)!$. All terms in the expansion of
$(B_i+a_iP_i)^{gm}$ are nonnegative by nefness. Keeping the term
containing $P_i^g$ and using $P_i^g\equiv (L^g)[F_i]$, we obtain
\[
 h^0(D)=\frac{D^{gm}}{(gm)!}
 \ge \frac{\binom{gm}{g}a_i^g}{(gm)!}(B_i^{gm-g}\cdot P_i^g)
 =\frac{L^g}{g!}\,a_i^g r_i=q a_i^g r_i.
\]
Let $W=H^0(A^m,\Vbundle\otimes\prod_i \mathcal I_{F_i}^{d_i})$,
the space of sections vanishing to order at least $d_i$ along each $F_i$.

\begin{proposition}[Dimension estimate]\label{prop:margin}
Uniformly in the weights and the common multiple $d$,
\[
 \frac{\operatorname{codim} W}{h^0(D)}
 \le \frac1q\left(\frac{2}{\delta m}\right)^g
       \sum_i\frac{\binom{d_i+g-1}{g}}{d_i^g}
 \le \frac{2^g}{q\delta^g m^{g-1}}.
\]
\end{proposition}
\begin{proof}
Fix $i$, write $I=\mathcal I_{F_i}$, and let $W_i$ be the space of
sections vanishing to order at least $d_i$ along $F_i$. The restriction sequence
\[
 0\longrightarrow \OO(D)\otimes I^{d_i}\longrightarrow \OO(D)
 \longrightarrow \OO(D)\otimes(\OO_{A^m}/I^{d_i})\longrightarrow 0
\]
bounds $\operatorname{codim} W_i$ by the dimension of the sections of
the last term. To bound this dimension, tensor the sequences
\[
 0\longrightarrow I^j/I^{j+1}\longrightarrow \OO_{A^m}/I^{j+1}
 \longrightarrow \OO_{A^m}/I^j\longrightarrow 0
 \qquad (0\le j<d_i)
\]
by $\OO(D)$. Since $I=p_i^*I_0$ and $p_i$ is flat, $I^j/I^{j+1}$
is a direct sum of copies of $\OO_{F_i}$ indexed by the degree-$j$
monomials in local parameters at $0\in A$. Each copy contributes at
most $r_i$ sections after twisting. Counting monomials of total degree
less than $d_i$ gives $\operatorname{codim} W_i\le\binom{d_i+g-1}{g}r_i$.

The block ideals involve disjoint sets of variables, so their powers
intersect in their product. Thus $W=\bigcap_i W_i$ and
$\operatorname{codim} W\le\sum_i\operatorname{codim} W_i$.
The first inequality follows from $h^0(D)\ge q a_i^g r_i$ and
$a_i=\delta m d_i/2$, and the second from
$\prod_{j=0}^{g-1}(d_i+j)\le g!d_i^g$.
\end{proof}
The proposition supplies the section lower bound required for the application of Siegel's lemma. We choose $m$ so that the last bound is less than $1/2$.
For the external bundle $\mathcal E=\boxtimes_i L^{(m+\delta)d_i}$, nefness of $D-\delta\sum_i d_iP_i$ similarly gives
\begin{equation}\label{eq:external-ratio}
 h^0(D)/h^0(\mathcal E)\ge (\delta/(m+\delta))^{gm}.
\end{equation}

\section{Vanishing monomials and a small section}\label{sec:arithmetic}
Use the coordinates and the origin height of \eqref{eq:origin-height}.
Put $N_i=(m+\delta)d_i$. In degree $N_i$ call a monomial admissible
if at least $d_i$ of its factors are among $X_1,\ldots,X_N$.
Write $\mathscr B$ for all products of admissible monomials, one per block.

\begin{lemma}\label{lem:adm}
For all sufficiently large divisible $d$ the admissible monomials
span $H^0(A,L^{N_i}\otimes I_0^{d_i})$ in each block, uniformly in
$s_i$. At every tuple with $z_i\ne0$ for every $i$,
\[
 h([b(\mathbf z)]_{b\in\mathscr B})
 =\sum_i N_i h_L(z_i)-\sum_i d_i h_0(z_i).
\]
\end{lemma}
\begin{proof}
Write $\delta=p/r$ in lowest terms and take $r\mid d$.
On the blowup $\pi:\widetilde A\to A$, the maps given by the original
coordinates and by $X_1,\ldots,X_N$ together embed $\widetilde A$
as the graph closure of projection from the origin: the latter
coordinates generate $I_0\otimes L$. The Segre--Veronese embedding
of this graph of bidegree $(mr+p-r,r)$ therefore gives a closed
immersion with bundle $(mr+p)\pi^*L-rE$. Its coordinates are precisely
the monomials of degree $mr+p$ having at least $r$ factors vanishing at
the origin, up to repetitions. Serre vanishing for the ideal of the
embedded graph implies that products of its coordinates span the
sections of every sufficiently high power. Apply this to the power
$d_i/r\ge d/r$. Pushing down identifies these sections with the
claimed space since the center is a smooth point.
For the height identity put $M=\max_{j\ge0}|X_j(z_i)|_v$ and
$M'=\max_{j\ge1}|X_j(z_i)|_v$. The largest allowed monomial in
this block has norm $M^{N_i-d_i}(M')^{d_i}$. Multiplying over the
blocks and summing the logarithms over the places yields the result.
\end{proof}

We will impose linear conditions by evaluation at torsion points.
The following form of Siegel's lemma allows the rows to be defined
over varying number fields.

\begin{lemma}
\label{surf:lem:algebraicrows}
Let $V\subset k^t$ be a subspace with $s=\dim_k V\ge\delta_0t>0$,
where $0<\delta_0\le1$. Suppose
$V_{\overline k}=V\otimes_k\overline k$ is the common kernel of
linear forms with algebraic coefficients and projective height at
most $H_0\ge0$. Then there is $0\ne x\in V$ with
\[
 h(x)\ll_{k,\delta_0} H_0+\log(2t).
\]
The bound is independent of the fields of definition of the rows.
\end{lemma}
\begin{proof}
If $V=k^t$, choose a coordinate vector. Otherwise choose $t-s$
independent defining rows $r_j$. Write $h_{\rm Ar}$ for the
logarithmic Arakelov height, using Euclidean norms at infinite
places. The exterior-product bound of \cite[\S2.9.8]{BG} gives
\[
 h_{\rm Ar}(V^\perp)
 \le\sum_{j=1}^{t-s}h_{\rm Ar}(r_j)
 \le(t-s)\left(H_0+\tfrac12\log t\right).
\]
Absolute heights are unchanged by extending the ground field, and
$V^\perp$ is defined over $k$. Apply \cite[Theorem 2.9.4]{BG} to
any full-rank $k$-matrix with this row space to obtain $0\ne x\in V$
with
\[
 h(x)\le\frac{t-s}{s}\left(H_0+\tfrac12\log t\right)
       +\frac{\log|\Delta_k|}{2[k:\QQ]},
\]
where $\Delta_k$ is the discriminant of $k$. The claimed estimate
follows from $s\ge\delta_0t$.
\end{proof}

Choose adapted coordinates as in \cite[\S2]{Remond} over the
original ground field. The linear forms $V_0,\ldots,V_g$ defining the
finite projection $f=[V_0:\cdots:V_g]:A\to\PP^g$ generate $L$. Put
\[
 \phi_{\mathbf s}=\sum_i s_ip_i,\qquad Q_0=\phi_{\mathbf s}^*L^d,
 \qquad\mathcal E=\boxtimes_iL^{(m+\delta)d_i}.
\]
Fix a rigidification of $L$ at the origin. By the theorem of the cube
\cite[Theorem 8.6.11]{BG}, the map $\alpha\mapsto\alpha^*L$ on
$\operatorname{Hom}(A^m,A)$ is quadratic since $L$ is symmetric.
Thus, writing the group law in $\Pic(A^m)$ additively and putting
$\alpha_i=[s_i]p_i$, we have
\[
 \left(\sum_i\alpha_i\right)^*L
 +\sum_{i<j}(\alpha_i-\alpha_j)^*L
 =m\sum_i\alpha_i^*L=m\sum_i s_i^2p_i^*L.
\]
Consequently $\Vbundle\otimes Q_0\simeq\mathcal E$. The sections
\[
 u_j=\phi_{\mathbf s}^*(V_{j-1}^{d}),\qquad 1\le j\le g+1,
\]
generate $Q_0$. Thus $\iota:P\mapsto(u_jP)_j$ embeds $W$ into $U^{g+1}$,
where $U=H^0(A^m,\mathcal E)$.

By Lemma~\ref{lem:adm} and the external tensor product formula,
a subset $\mathscr E\subset\mathscr B$ is a basis of the external
sections satisfying all block vanishing conditions. Measure coefficient
heights in this basis by concatenating the coefficient vectors of the
tuple. If $u_jP$ has coordinates $(c_{j,b})_{b\in\mathscr E}$ in this basis,
then $\sum_{b\in\mathscr E}c_{j,b}b$ is a multihomogeneous polynomial
representing $u_jP$, with the same coefficient height. We use this
representative in the norm estimate.

\begin{proposition}\label{prop:smallaux}
If the upper bound in Proposition~\ref{prop:margin} is less than
$1/2$, there is $0\ne P\in W$, over the chosen number field, with
$h_{\rm coeff}((u_jP)_j)\ll S_d$.
\end{proposition}
\begin{proof}
Let $T\subset U$ be the external vanishing space spanned by $\mathscr E$.
In $T^{g+1}$ impose the linear relations $u_1R_j=u_jR_1$ for $2\le j\le g+1$.
Every tuple $(u_jP)_j$ with $P\in W$ satisfies these relations.
Conversely, the relations give $u_1(u_jR_\ell-u_\ell R_j)=0$ for all
$j,\ell$. Since $A^m$ is integral and $u_1$ is a nonzero section,
we may cancel $u_1$. Thus the local sections $R_j/u_j$ agree on
overlaps of the open sets $\{u_j\ne0\}$, which cover $A^m$ because
the $u_j$ generate $Q_0$. They glue to a section $P$ of $\Vbundle$.
On each such open set $u_j$ trivializes $Q_0$, so $P=R_j/u_j$
inherits the prescribed vanishing of $R_j$ along every $F_i$.
Hence $P\in W$ and the common kernel is $\iota(W)$. Using
$\dim T\le h^0(\mathcal E)$, Proposition~\ref{prop:margin}, and
\eqref{eq:external-ratio}, we obtain
\[
 \frac{\dim\iota(W)}{\dim T^{g+1}}
 \ge \frac{h^0(D)}{2(g+1)h^0(\mathcal E)}
 \ge \frac{1}{2(g+1)}\left(\frac{\delta}{m+\delta}\right)^{gm}.
\]

We now evaluate the relations at torsion tuples. These points are Zariski
dense, so the resulting rows define the same kernel, and finitely many
span its annihilator. Each nonzero row consists, up to signs, of
products of coordinates of $[u_j(\mathbf z)]_j$ and of the monomial
evaluation vector. The first vector has height $O(d)$ since
$\phi_{\mathbf s}$ takes torsion to torsion and the generators define a
height for $L$. A nonzero monomial vector has height at most
$\sum_i N_i h_L(z_i)=O(S_d)$ by comparison with the full Veronese
vector. Thus each nonzero row, being a subvector of the tensor
product of the two vectors up to signs, has height $O(S_d)$.
The kernel is defined over $k$ even though the torsion tuples
need not be. Moreover,
$\dim T^{g+1}\le(g+1)q^m\prod_i N_i^g$ by Riemann--Roch, so the
logarithm of the ambient dimension is $O(S_d)$. Applying
Lemma~\ref{surf:lem:algebraicrows} gives the desired nonzero tuple
over $k$, with an implied constant that may depend on $k$.
\end{proof}

\section{A global differentiation estimate}\label{sec:local}
On the chart $V_0\ne0$ of the projection $f$ fixed in
Section~\ref{sec:arithmetic}, put
\[
 \xi=(\xi_1,\ldots,\xi_g)=(V_1/V_0,\ldots,V_g/V_0),\qquad w_j=X_j/V_0\quad(0\le j\le N).
\]
Let $\widetilde q_j(\xi,Y)\in k(\xi)[Y]$ be the monic minimal polynomial of $w_j$. Choose an effective divisor $D_*$ containing the ramification
locus of $f$, the zeros of $V_0$ and the $X_j$, and the inverse images
of the poles of the coefficients and the zeros of the discriminants
of the $\widetilde q_j$. Such a divisor exists since the extensions are separable
and no coordinate vanishes identically on $A$.
On $U_*=A\setminus D_*$ the $\xi_1,\ldots,\xi_g$ give local coordinates and
$w_j\,\partial_Y\widetilde q_j(\xi,w_j)\ne0$ for every $j$.

Choose local parameters $\boldsymbol\theta_i$ at $z_i$ in each block.
In a local frame, write the expansion of a nonzero section $R$ at $\mathbf z$ as
\[
 R=\sum_{\boldsymbol\alpha}a_{\boldsymbol\alpha}
    \prod_i\boldsymbol\theta_i^{\alpha_i}.
\]
Its index is
\[
 \ind_{\mathbf z,\mathbf d}(R)=
 \min_{a_{\boldsymbol\alpha}\ne0}\sum_i\frac{|\alpha_i|}{d_i}.
\]
Multiplication by a unit and separate changes of parameters in the
blocks preserve the index. Indeed, neither operation can decrease the
least weight, and applying the inverse gives equality.

We use the monomial estimate following Lemma~5.1 of \cite{Dill}.
The point here is that the estimate applies to any chosen family
of monomials, in particular to a basis of admissible monomials.

\begin{lemma}[Dill's monomial differentiation estimate]\label{lem:dill-monomials}
Let $\mathbf z\in U_*^m(\overline k)$, and let $\mathcal B$ be a
nonempty family of coordinate monomials of common multidegree
$(N_1,\ldots,N_m)$. Regard each monomial as an affine function by
dividing by the section $\prod_i p_i^*V_0^{N_i}$ before differentiating.
Let $\mathscr D$ be a product of divided derivatives in the projection
parameters, of total order $\nu_i$ in block $i$. If the differentiated
evaluation vector is nonzero, then
\[
 h([\mathscr D b(\mathbf z)]_{b\in\mathcal B})
 \le h([b(\mathbf z)]_{b\in\mathcal B})
 +C_0\sum_i N_i+C_1\sum_i \nu_i(1+\widehat h_L(z_i)).
\]
The constants depend only on the fixed embedding and adapted coordinates.
\end{lemma}
\begin{proof}
Write $e_v=1$ at an infinite place and $e_v=0$ otherwise. For each
block, \cite[Lemma 5.1]{Dill} gives a factor
$B_{i,v}=|c_i|_v^{-2}C_{i,v}$, independent of $j$ and $\alpha$, such
that, with $\partial_i^{[\alpha]}=\partial_i^\alpha/\alpha!$,
\[
 \left|\partial_i^{[\alpha]}(X_j/V_0)(z_i)\right|_v
 \le |(X_j/V_0)(z_i)|_v B_{i,v}^{|\alpha|}.
\]
In our notation we may take
\[
 c_i=\prod_{j=0}^N w_j(z_i)\,\partial_Y\widetilde q_j(\xi(z_i),w_j(z_i))\ne0.
\]
After dehomogenization, the relation in
\cite[\S2, before Corollary 2.2]{Dill} is a power
$\widetilde q_j(\xi,Y)^{b_j}$ of the minimal polynomial. Since
$\widetilde q_j(\xi,w_j)=0$, only the term in which each factor is differentiated
once contributes at $Y=w_j$. Thus
\[
 \left.\frac{1}{b_j!}\partial_Y^{b_j}
 \bigl(\widetilde q_j(\xi,Y)^{b_j}\bigr)\right|_{Y=w_j}
 =\bigl(\partial_Y\widetilde q_j(\xi,w_j)\bigr)^{b_j}.
\]
This gives the displayed choice of roots in Dill's formula for $c_i$.
The divided Leibniz rule gives
\[
 |\mathscr D b(\mathbf z)|_v
 \le |b(\mathbf z)|_v
       \prod_{i=1}^m 2^{e_v(\nu_i+gN_i)} B_{i,v}^{\nu_i}
 \qquad(b\in\mathcal B).
\]
Indeed, if the multi-index in block $i$ is $\alpha_i$, the divided
Leibniz rule distributes each entry $\alpha_{ij}$ among $N_i$ factors. Blocks with $N_i=0$ have $\nu_i=0$ by
the nonvanishing hypothesis and may be omitted.
The number of summands in this block is therefore
$\prod_{j=1}^g\binom{\alpha_{ij}+N_i-1}{N_i-1}\le 2^{\nu_i+gN_i}$.
At a finite place the ultrametric inequality requires no such factor.
Take the maximum over $b\in\mathcal B$ at each place and sum the
logarithms with weights $n_v$. The $c_i$ cancel by the product
formula. Since the coordinate relations are fixed, Dill's expression
for $C_{i,v}$ gives $\sum_v n_v\log C_{i,v}\ll 1+h_L(z_i)$.
The result follows from $h_L=\widehat h_L+O(1)$.
\end{proof}

\begin{lemma}\label{lem:dilljet}
Let $P$ be the section of Proposition~\ref{prop:smallaux} and
$\mathbf z\in U_*^m$. Give a parameter in block $i$ weight $1/d_i$.
Choose a nonzero Taylor coefficient of $P$ at $\mathbf z$ of
least weight and let $\nu_i$ be its order in block $i$. Then
\[
 \sum_i d_i h_0(z_i)\le
 \delta\sum_i d_i\widehat h_L(z_i)
 +d\sum_{i<j}\widehat h_L([s_i]z_i-[s_j]z_j)
 +C\sum_i \nu_i(1+\widehat h_L(z_i))+O(S_d).
\]
The coefficient $C$ depends only on the fixed coordinate data.
\end{lemma}
\begin{proof}
Write $u_jP=\sum_{b\in\mathscr E}c_{j,b}b$ as in
Proposition~\ref{prop:smallaux}, and let $\mathscr D$ select the
chosen coefficient of $P$. Choose a local frame of $Q_0$ and use the induced frame of
$\Vbundle\simeq\mathcal E\otimes Q_0^{-1}$, with $\mathcal E$
trivialized by $\prod_i p_i^*V_0^{N_i}$. Thus
\[
 \sum_{b\in\mathscr E}c_{j,b}\,\mathscr D b(\mathbf z)
 =\mathscr D(u_jP)(\mathbf z)=u_j(\mathbf z)\mathscr DP(\mathbf z).
\]
Indeed, every other term of the divided Leibniz rule involves a
derivative of $P$ of smaller weight and hence vanishes at $\mathbf z$.
Since $\mathscr DP(\mathbf z)\ne0$ and the $u_j$ generate $Q_0$,
the vector on the left represents $[u_j(\mathbf z)]_j$.
In particular the differentiated monomial vector is nonzero.
The original monomials are all nonzero on $U_*^m$.
Multiplication by $(c_{j,b})$ costs at most
$h_{\rm coeff}((u_jP)_j)+\log\#\mathscr E=O(S_d)$ in height.
Applying Lemma~\ref{lem:dill-monomials} and then enlarging the
undifferentiated family from $\mathscr E$ to $\mathscr B$ gives
\[
 h([u_j(\mathbf z)]_j)
 \le h([b(\mathbf z)]_{b\in\mathscr B})
     +C\sum_i\nu_i(1+\widehat h_L(z_i))+O(S_d).
\]
By Lemma~\ref{lem:adm} the first height on the right is
$\sum_i N_i h_L(z_i)-\sum_i d_i h_0(z_i)$, while the height on the
left is $d\widehat h_L(\phi_{\mathbf s}(\mathbf z))+O(d)$.
Replace $h_L$ by $\widehat h_L+O(1)$ and use the quadratic identity
\[
 \sum_i N_i\widehat h_L(z_i)-d\widehat h_L(\phi_{\mathbf s}(\mathbf z))
 =\delta\sum_i d_i\widehat h_L(z_i)
   +d\sum_{i<j}\widehat h_L([s_i]z_i-[s_j]z_j),
\]
which gives the asserted inequality.
\end{proof}

\section{Norm transfer and hypersurface extraction}\label{sec:extraction}
The projection $f$ of Section~\ref{sec:arithmetic} is finite flat by
miracle flatness and is \'etale throughout $U_*$. Put
\[
 \deg f=L^g,\qquad \Delta=(\deg f)^m,\qquad
 c=\Delta(m+\delta),
\]
and write $\varphi=f^m$.
\begin{lemma}[Norm of an external section]\label{surf:lem:externalnorm}
Let $0\ne R\in H^0(A^m,\mathcal E)$ and fix a polynomial
representative of multidegree $(N_1,\ldots,N_m)$, whose coefficient
height we denote by $h_{\rm coeff}(R)$. Then its norm is a nonzero
polynomial
\[
 F=\Nm_{\varphi}R\in H^0((\PP^g)^m,\OO(e_1,\ldots,e_m)),
 \qquad e_i=\Delta N_i=cd_i,
\]
and
\[
 h_{\rm coeff}(F)\le\Delta h_{\rm coeff}(R)+CS_d.
\]
If $f$ is \'etale at every $z_i$, then
\[
 \ind_{\varphi(\mathbf z),\mathbf e}(F)
 \ge c^{-1}\ind_{\mathbf z,\mathbf d}(R).
\]
Constants are independent of the weights.
\end{lemma}
\begin{proof}
The imposed divisibility makes $N_i$ integral. Since
$\mathcal E=\varphi^*\OO(N_1,\ldots,N_m)$, the projection formula for
norms gives the displayed bundle. The norm is nonzero because the
source is integral. To compare indices, work over $\overline k$, put
$\mathbf y=\varphi(\mathbf z)$, and trivialize the target bundle near
$\mathbf y$. Over the completed local ring at $\mathbf y$ the finite
algebra splits as a product indexed by the points above $\mathbf y$.
The norm is the determinant of multiplication by $R$, hence is the
product of the determinants on these factors. Since $\varphi=f^m$
is \'etale at $\mathbf z$, the factor there is the completed target
ring itself, with the parameters identified block by block. Thus in
that ring $F=R_{\mathbf z}G$, where $R_{\mathbf z}$ is the local
expansion of $R$ and $G$ is the product of the remaining determinants.
Weighted orders add under multiplication, so
\[
 \ind_{\mathbf y,\mathbf e}(F)
 =c^{-1}\ind_{\mathbf y,\mathbf d}(F)
 \ge c^{-1}\ind_{\mathbf z,\mathbf d}(R),
\]
since $G$ is regular and $e_i=cd_i$.

For the height estimate, write $|P|_v$ for the maximum
of the $v$-adic absolute values of the coefficients of a polynomial $P$.
Working over $\overline{k_v}$, put
\[
 B_v=\max\left\{1,\sup_{x\in A(\overline{k_v})}
 \frac{\max_{0\le j\le N}|X_j(x)|_v}
      {\max_{0\le j\le g}|V_j(x)|_v}\right\}.
\]
Since the $V_j$ have no common zero on $A$, the projective
Nullstellensatz gives $B_v<\infty$ and $B_v=1$ for almost all $v$.
Indeed, for some fixed $a$ we can write
$X_j^a=\sum_{\ell=0}^g P_{j\ell}V_\ell$ on $A$, with $P_{j\ell}$
homogeneous of degree $a-1$. Normalize $\max_j|X_j(x)|_v=1$
and apply this identity to a coordinate attaining the maximum.

Now represent each block of $\mathbf y\in(\PP^g)^m(\overline{k_v})$
by a vector $y_i$ with $\max_j|y_{ij}|_v=1$. For each
$\mathbf x\in\varphi^{-1}(\mathbf y)$ choose representatives $x_i$
such that $(V_0(x_i),\ldots,V_g(x_i))=y_i$. Then
$\max_j|X_j(x_i)|_v\le B_v$. Since $R$ has at most
$(N+1)^{\sum_i N_i}$ monomials, we have
\[
 |R(\mathbf x)|_v\le |R|_v
 \bigl((N+1)^{e_v}B_v\bigr)^{\sum_i N_i},
 \qquad e_v=\begin{cases}1&v\mid\infty,\\0&v\nmid\infty.\end{cases}
\]
Writing $m_{\mathbf x}$ for the multiplicity of $\mathbf x$ in the
fiber, we obtain
\[
 |F(\mathbf y)|_v
 =\prod_{\mathbf x\in\varphi^{-1}(\mathbf y)}
 |R(\mathbf x)|_v^{m_{\mathbf x}}
 \le |R|_v^\Delta\bigl((N+1)^{e_v}B_v\bigr)^{cS_d},
\]
since $\sum_{\mathbf x}m_{\mathbf x}=\Delta$ and
$\Delta\sum_i N_i=cS_d$. By the Gauss norm formula at finite places
and Cauchy's estimate on the unit polytorus at infinite places,
$|F|_v\le\sup_{\mathbf y}|F(\mathbf y)|_v$ with the above normalization.
Taking logarithms and summing with weights $n_v$ gives
\[
 h_{\rm coeff}(F)\le\Delta h_{\rm coeff}(R)
 +cS_d\left(\log(N+1)+\sum_v n_v\log B_v\right).
\]
Compare \cite[Lemma 5.5]{Remond} and \cite[\S4]{Dill}.
\end{proof}

To obtain a hypersurface in a single factor, we use
R\'emond's effective form of Faltings' product theorem
\cite[Theorem 5.6]{Remond} (see also \cite{RemondProduit}).
For expositions of the product theorem, see \cite[\S7.6]{BG},
\cite[\S18]{Vojta} and Bombieri's account \cite{BombieriRevisited}.

\begin{lemma}[One-factor product theorem]\label{surf:lem:onefactor}
Fix $g,m\ge2$ and $\sigma>0$. There are constants $R_0,C\ge1$
depending only on $g,m,\sigma$ with the following property over
every number field $k$. If a nonzero multihomogeneous polynomial $F$
over $k$ of positive multidegrees
$(e_1,\ldots,e_m)$ has index at least $\sigma$ at
$\mathbf y\in(\PP^g(k))^m$ and $e_i/e_{i+1}\ge R_0$, then for
some $\ell$ there is a nonzero homogeneous polynomial
$U\in k[Y_0,\ldots,Y_g]$ with
\[
 U(y_\ell)=0,\qquad \deg U\le C,\qquad
 e_\ell h_{\rm coeff}(U)\le C\left(h_{\rm coeff}(F)+\sum_i e_i\right).
\]
\end{lemma}
\begin{proof}
Apply R\'emond's theorem with all factor dimensions
equal to $g$, so that $u=gm$ in his notation. His index
\cite[\S5.2]{Remond} is the minimum of $\sum_i|\alpha_i|/e_i$,
as in Section~\ref{sec:local}. Choose
$0<\sigma_0<\sigma$ with $\sigma_0/m\le(2u^2)^{-u}$ and take
$R_0=(m/\sigma_0)^u$. The index is strictly greater than $\sigma_0$,
and the theorem gives $\deg U\le R_0$. In its height estimate,
$h(\PP^g)$ depends only on $g$, the terms multiplied by $e_\ell$
are $O_{g,R_0}(e_\ell)$, and the logarithmic term is
$O_{g,m}(\log(\sum_i e_i))$. This gives the asserted bound uniformly
in $k$.
\end{proof}

\goodbreak
The cone and height separation conditions in the next
lemma are those of Vojta \cite[(10.4.1)--(10.4.3)]{Vojta} and go back
to Mumford \cite{Mumford65}. We adapt only the rounding of the weights.

\begin{lemma}[Selection and balancing]\label{surf:lem:selection}
Let $\Sigma\subset A(k)$ be infinite.
Fix $m\ge2$, $0<\beta\le\sqrt2-1$, a cone width $\alpha>0$,
a height separation $\Lambda\ge1$, and $t_0>0$.
There are $z_1,\ldots,z_m\in\Sigma$, positive integers $s_i$ with
$s_m=1$, and $\tau>0$ such that, writing $h_i=\widehat h_L(z_i)$ and $v_i$
for the images of $z_i$ in $A(k)\otimes_{\ZZ}\mathbf R$ with norm
$\|v_i\|^2=h_i$,
\[
 h_1\ge t_0,\qquad h_{i+1}\ge\Lambda h_i,\qquad
 \left\|\frac{v_i}{\sqrt{h_i}}-\frac{v_j}{\sqrt{h_j}}\right\|\le\alpha,
\]
\[
 \tau\le s_i\sqrt{h_i}\le(1+\beta)\tau,\qquad
 \frac{s_i^2}{s_{i+1}^2}\ge\frac{h_{i+1}}{(1+\beta)^2h_i}.
\]
Consequently
\[
 \widehat h_L([s_i]z_i-[s_j]z_j)\le[\beta+(1+\beta)\alpha]^2\tau^2.
\]
\end{lemma}
\begin{proof}
By Mordell--Weil and positivity of the canonical height
\cite[Sections 9.2--9.3 and 10.6]{BG}, the unit directions
of nontorsion points lie on a finite-dimensional sphere, and $\Sigma$
contains only finitely many torsion points. A finite
cover by sets of diameter at most $\alpha$ has a member containing
infinitely many points of $\Sigma$, of unbounded height by Northcott
\cite[Theorem 2.4.9]{BG}. Choose $m$ such points with $h_1\ge t_0$
and $h_{i+1}\ge\max(\Lambda,\beta^{-2})h_i$. Put
\[
 \tau=\sqrt{h_m},\qquad s_i=\left\lceil\tau/\sqrt{h_i}\right\rceil.
\]
For $i<m$, $\sqrt{h_i}\le\beta\tau$, so rounding adds at most
$\beta\tau$ to $s_i\sqrt{h_i}$; for $i=m$ there is no rounding.
This proves the balancing and ratio bounds. Finally the triangle
inequality gives
\[
 \|s_iv_i-s_jv_j\|
 \le |s_i\sqrt{h_i}-s_j\sqrt{h_j}|+s_j\sqrt{h_j}\alpha
 \le[\beta+(1+\beta)\alpha]\tau.
\]
\end{proof}

We now put everything together to prove the hypersurface extraction
result, Proposition~\ref{surf:prop:gcdcurve}.

\begin{proof}[Proof of Proposition~\ref{surf:prop:gcdcurve}]
Choose $0<\delta<\min(1,\epsilon/8)$ rational and $m\ge2$
large enough for Proposition~\ref{prop:smallaux}. Use the constant
$C\ge1$ of Lemma~\ref{lem:dilljet} to fix
$\sigma_*=\min(1,m\epsilon/(8C))$. Take the ratio bound $R_0$ of
Lemma~\ref{surf:lem:onefactor} for $\sigma=\sigma_*/c$.
Choose $\alpha,\beta$ so that
$\binom m2[\beta+(1+\beta)\alpha]^2\le m\epsilon/4$ and
$0<\beta\le\sqrt2-1$. Select the tuple and weights by
Lemma~\ref{surf:lem:selection} with $\Lambda=2R_0$ and $t_0$
arbitrarily large. If any selected point lies outside $U_*$, a component of $D_*$ through that point proves
the assertion once $t_0$ exceeds $M_0$ times one plus the largest
component height. Include the component degrees in $B$.

Otherwise take $d$ sufficiently large and divisible, choose the
section $P$ of Proposition~\ref{prop:smallaux}, and put
$h_i=\widehat h_L(z_i)$ and $T=d\tau^2$. Balancing gives
$T\le d_i h_i\le (1+\beta)^2T\le2T$ and
$d_i/d_{i+1}\ge\Lambda/(1+\beta)^2\ge R_0$.
Since $z_i\in\Sigma$, the left side of Lemma~\ref{lem:dilljet} is
at least $\epsilon\sum_i d_i h_i\ge m\epsilon T$. On the right,
\[
 \delta\sum_i d_i h_i\le 2\delta mT,\qquad
 d\sum_{i<j}\widehat h_L([s_i]z_i-[s_j]z_j)
 \le \binom m2[\beta+(1+\beta)\alpha]^2T.
\]
Our choices of $\delta,\alpha,\beta$ bound their sum by $m\epsilon T/2$.
If the index $\rho=\sum_i\nu_i/d_i$ were less than $\sigma_*$, then
\[
 C\sum_i\nu_i h_i
 = C\sum_i(\nu_i/d_i)(d_i h_i)
 \le 2CT\rho\le m\epsilon T/4.
\]
Also $\rho<1$ gives $\sum_i\nu_i\le S_d$. The jet estimate would
therefore give $m\epsilon T/4\le O(S_d)$, whereas
$S_d/T=\sum_i(d_i h_i)/(Th_i)\le2m/t_0$.
Taking $t_0$ sufficiently large gives a contradiction. Thus $P$ has
index at least $\sigma_*$. Multiplication by the regular section
$u_1$ preserves this lower bound, and Proposition~\ref{prop:smallaux}
bounds the coefficient height of $R_1=u_1P$ by $O(S_d)$.
Lemma~\ref{surf:lem:externalnorm} gives a norm polynomial of index
at least $\sigma_*/c$ and coefficient height $O(S_d)$. The point $f^m(\mathbf z)$
is $k$-rational, as required by Lemma~\ref{surf:lem:onefactor}.
That lemma supplies $\ell$ and a bounded-degree equation $U$.
Since $e_\ell=cd_\ell$ and $\sum_i e_i=cS_d$, we have
\begin{equation}\label{eq:onefactor}
 U(f(z_\ell))=0,\qquad d_\ell(1+h_{\rm coeff}(U))\ll S_d.
\end{equation}
Since $f$ is finite and surjective, $U(V_0,\ldots,V_g)$ cuts out a
proper hypersurface on $A$ containing $z_\ell$. Choose a geometrically
integral component $V$ through $z_\ell$. The section belongs to
$L^{\deg U}$, so $\deg_L V\le (L^g)\deg U$. Substitution of the fixed
linear forms $V_j$ in a polynomial of bounded degree increases its
coefficient height by at most $O(1)$. The arithmetic B\'ezout bound
for a component of a hypersurface section therefore gives
\[
 h_{\mathrm{Ch}}(V)\ll 1+h_{\rm coeff}(U).
\]
Indeed, the component estimate in the proof of
\cite[Proposition 3.1]{Remond} bounds the height of $V$ by
$\deg U$ times the height of $A$ plus $L^g$ times the modified
height of the substituted polynomial. The latter height is at most
$h_{\rm coeff}(U)+O(1)$ since the degree is bounded. See also
\cite[Theorem 5.5.1]{BGS}.

Consequently
\[
 \frac{1+h_{\mathrm{Ch}}(V)}{\widehat h_L(z_\ell)}
 \ll_k\frac{S_d}{T}\le\frac{2m}{t_0}.
\]
Choose $t_0$ large enough to make this less than $1/M_0$.
For the degree bound take the maximum of the degrees of the
components of $D_*$ and $(L^g)$ times the product theorem's bound
for $\deg U$. The latter bound depends only on $m,g,\sigma_*/c$. The constant
$C$ used to define $\sigma_*$ comes from Lemma~\ref{lem:dilljet}, through
Lemma~\ref{lem:dill-monomials}, and is independent of the field. The field dependence in Siegel's
lemma enters the terms of order $S_d$ in the jet and coefficient
estimates. It affects the choice of $t_0$ alone. Thus the same $B$
works over every finite extension.
\end{proof}

\section{Proof of Theorem~\ref{thm:intro-blowup}}
\begin{proof}
Fix a symmetric ample line bundle $L$ on $A$ and write $y=\pi(x)$.
Since $\mathcal I_Y\OO_X=\OO_X(-E)$, we have
$h_E(x)=h_Y(y)+O(1)$ off $E$. Let $P_1,\ldots,P_r$ be the geometric points of
$\operatorname{Supp}Y$. For some $m\ge1$ we have
$\prod_i\mathcal I_{P_i}^{m}\subseteq\mathcal I_Y$, so monotonicity,
additivity, and translation give
\[
 h_Y(y)\le m\sum_{i=1}^r h_0(y-P_i)+O(1).
\]
Fix $\delta>0$ and put $\eta=\delta/(2mr)$. Apply
Theorem~\ref{surf:thm:main} to each $y-P_i$ over $F(P_1,\ldots,P_r)$.
Outside the inverse image of $\bigcup_i\bigl(P_i+(\{0\}\cup Z_\eta)\bigr)$
this gives
\[
 h_E(x)\le m\eta\sum_{i=1}^r\widehat h_L(y-P_i)+O_{F,\delta}(1)
         \le 2mr\eta\,\widehat h_L(y)+O_{F,\delta}(1).
\]
Here $\widehat h_L(y-P_i)\le 2\widehat h_L(y)+2\widehat h_L(P_i)$,
the $P_i$ are fixed, and $2mr\eta=\delta$. The union is Galois stable
because Galois permutes the $P_i$ and preserves $Z_\eta$; in particular
its inverse image is defined over $k$ and independent of $F$.

If $D\ne0$, let
$W=\pi(\operatorname{Supp}D)$ with its reduced structure. This is a
proper closed subset of $A$, and $(\mathcal I_W\OO_X)^a\subseteq
\OO_X(-D)$ for some $a\ge1$, since the pulled-back ideal vanishes
on $\operatorname{Supp}D$. Thus, off $\pi^{-1}(W)$,
\[
 m_{D,S}(x)\le a\,m_{W,S}(y)+O(1)
                \le \delta\widehat h_L(y)+O_{F,S,\delta}(1).
\]
For the last inequality write $W=W_1\cup\cdots\cup W_s$ over $F$
with each $W_j$ irreducible. Given $\xi>0$, apply Faltings'
approximation theorem \cite[Theorem 2]{Faltings} to each $W_j$ at
$v\in S$ with coefficient $\xi/s$. Since
$\prod_j\mathcal I_{W_j}\subseteq\mathcal I_W$, we obtain off $W$
\[
 \lambda_{W,v}(y)\le\sum_{j=1}^s\lambda_{W_j,v}(y)+O(1)
 \le \xi\widehat h_L(y)+O_{F,v,\xi}(1),
\]
absorbing the finitely many exceptions into the constant.
Choose $\xi$ so that $a\xi\sum_{v\in S}n_v\le\delta$.
For $D=0$ the same bound is immediate.
Since $H$ is ample, $\widehat h_L\circ\pi\le c h_H+O(1)$ for a fixed
$c>0$. Taking $2c\delta\le\epsilon$ proves the first inequality,
with the exceptional set independent of $F$ and $S$.

If $X$ is smooth, the pullback of a nowhere vanishing two-form on $A$
has an effective divisor $R\sim K_X$ supported on $E$, since $\pi$
is an isomorphism off $E$. Choose $b\ge1$ with $R\le bE$.
Then $h_{K_X}\le b h_E+O(1)$ off $E$, and the two estimates above
with $(b+1)c\delta\le\epsilon$ give the second inequality.
\end{proof}

\section{Divisibility sequences}\label{surf:sec:divisibility}
Taking $D=0$ in Theorem~\ref{thm:intro-blowup} gives the case of
Vojta's conjecture assumed in \cite[Theorem 3 and Proposition 9]{SilvermanGCD}
for abelian surfaces. We use Theorem~\ref{surf:thm:main} directly to
specify the exceptional subgroups in the product case.

\begin{proof}[Proof of Corollary~\ref{surf:cor:ellipticdivisibility}]
Take
$L=\pi_1^*(O_1)+\pi_2^*(O_2)$, where $O_i$ is the origin of $E_i$.
The finite-place calculation in \cite[(4)]{SilvermanGCD}
applies factor by factor, giving $\log\gcd(D_P,D_Q)\le h_0(P,Q)+O(1)$.
Since $x$ has pole divisor $2(O_i)$ on each factor,
$2\widehat h_L(P,Q)=\log(H(P)H(Q))+O(1)$.
For an elliptic subgroup $G$, intersecting with the two summands of $L$
gives $L\cdot G=\deg(\pi_1|_G)+\deg(\pi_2|_G)$, with a constant
projection contributing zero. Choose $\delta$ so that
\[
 (2\epsilon)^{-1}<\delta^{-1}<\lfloor(2\epsilon)^{-1}\rfloor+1.
\]
Since $L\cdot G$ is an integer, $L\cdot G<1/\delta$ is equivalent to
$L\cdot G\le 1/(2\epsilon)$. Outside these subgroups,
Theorem~\ref{surf:thm:main} therefore gives
\[
 \log\gcd(D_P,D_Q)\le \tfrac{\delta}{2}\log(H(P)H(Q))+O(1).
\]
Since $\delta/2<\epsilon$, the constant is absorbed for sufficiently
large $H(P)H(Q)$, leaving only finitely many rational pairs. For the non-CM case, compose
the dual of a nonconstant projection $G\to E$ with the inclusion
$G\hookrightarrow E^2$. Since $\operatorname{End}_{\overline\QQ}(E)=\ZZ$,
the resulting map has the form $T\mapsto(mT,nT)$ with $m,n\in\ZZ$.
Dividing by their gcd leaves the image unchanged by surjectivity of
multiplication on $E$. For coprime $m,n$ the map has trivial kernel,
so $L\cdot G=m^2+n^2$ (cf.\ \cite[Theorem 3]{SilvermanGCD}).
\end{proof}

For clarity, consider the two-index estimate of
\cite[Example 2]{SilvermanGCD} for independent $P,Q\in E(\QQ)$.
No pair $(mP,nQ)$ with $m,n\ge1$ lies on an elliptic subgroup $G$
of $E^2$. Indeed, such a pair has infinite order, so its multiples
would be Zariski dense in $G$, forcing $G$ to be defined over $\QQ$.
Since $mP$ and $nQ$ have infinite order, both projections
$p_i:G\to E$ would be nonconstant, hence isogenies over $\QQ$.
Composing $p_2$ with the dual of $p_1$ gives an element
$[a]\in\operatorname{End}_{\QQ}(E)=\ZZ$, whence
$[a]mP=[\deg p_1]nQ$, a contradiction.
By Siegel's theorem, $\log H(rP)\sim 2\log D_{rP}$ as $r\to\infty$,
and similarly for $Q$. In particular $H(rP)\ll D_{rP}^3$ and
$H(rQ)\ll D_{rQ}^3$ for all $r\ge1$. Apply the corollary with
$\epsilon/6$ and absorb the finitely many exceptional pairs into
the constant.

\paragraph{Abelian divisibility sequences.}
Let $A/k$ be an abelian surface and let $P\in A(k)$ generate a
Zariski-dense subgroup. Write $\mathcal I_0$ for the zero-section
ideal on the N\'eron model $\mathcal A$ over $\OO_k$. Following
Silverman \cite[\S6]{SilvermanGCD}, let $\mathfrak D_{nP}$ be the
ideal of $\OO_k$ obtained by pulling back $\mathcal I_0$ along the
section $nP$. Over $\QQ$ its positive generator is Silverman's
$D_{nP}$. We give the argument of \cite[Propositions 8 and 9(b)]{SilvermanGCD}
over $k$.

For $r\ge1$ we have $[r]^{-1}\mathcal I_0\cdot\OO_{\mathcal A}\subseteq\mathcal I_0$ as ideals, since $[r]$
preserves the zero section. Pulling back along $nP$ gives
$\mathfrak D_{rnP}\subseteq\mathfrak D_{nP}$, that is,
$\mathfrak D_{nP}\mid\mathfrak D_{rnP}$. In the notation of \eqref{eq:origin-height},
\[
 \frac{\log\Nm\mathfrak D_{nP}}{[k:\QQ]}
 =\sum_{v\nmid\infty}n_v\lambda_{0,v}(nP)+O(1)
 \le h_0(nP)+O(1).
\]
Indeed, outside finitely many places the embedding extends over
the ring of integers locally at $v$ and the coordinates $X_1,\ldots,X_N$
generate the twisted zero-section ideal there. At each remaining finite
place both local functions are Weil functions for the origin and differ
by a bounded amount on $A(k_v)\setminus\{0\}$. The inequality follows
from the nonnegativity of the archimedean terms in \eqref{eq:origin-height}.

The subgroup $[n](\ZZ P)=\ZZ(nP)$ is Zariski dense for every $n\ge1$,
since $[n]$ is surjective. Thus no $nP$ lies in a proper elliptic
subgroup or at the origin. Theorem~\ref{surf:thm:main} and
$\widehat h_L(nP)=n^2\widehat h_L(P)$ give, for every $\eta>0$,
\[
 0\le\frac{\log\Nm\mathfrak D_{nP}}{[k:\QQ]\,n^2}
 \le \eta\widehat h_L(P)+O_{k,\eta}(n^{-2}).
\]
Taking the limit superior as $n\to\infty$ and then letting $\eta\to0$
gives $\log\Nm\mathfrak D_{nP}=o(n^2)$.

On $E_1\times E_2$ the zero-section ideal is the sum of the two
pulled-back zero-section ideals. Over $\QQ$ this gives
$D_{n(P,Q)}=\gcd(D_{nP},D_{nQ})$. If the curves are geometrically
nonisogenous and both points are nontorsion, the identity component
of the Zariski closure of $\ZZ(P,Q)$ projects onto both curves.
If it were one-dimensional, these projections would give isogenies
to both curves, contradicting nonisogeny.
Thus $(P,Q)$ generates a Zariski-dense subgroup, as asserted.

\bigskip

\textsc{Aaron Levin}, Department of Mathematics, Michigan State University, 619 Red Cedar Road, East Lansing, MI 48824.

\emph{E-mail address:} \texttt{levina@msu.edu}

\end{document}